\documentclass[11pt, a4paper]{article}
\usepackage[utf8]{inputenc}
\usepackage{lmodern}
\usepackage{bbm, bm}

\usepackage[margin = 1in]{geometry}
\usepackage{amsfonts,amsmath,amssymb,amsthm}
\usepackage{amsthm}
\usepackage{mathtools}
\usepackage{graphicx,subcaption}
\usepackage{booktabs}
\usepackage{tabularx}
\usepackage{enumitem}
\usepackage{lipsum}
\usepackage{hyperref}
\usepackage{multicol}
\hypersetup{
   colorlinks = true,
   citecolor = blue,
   urlcolor = teal,
   linkcolor = purple
}
\usepackage{multirow}
\usepackage[makeroom]{cancel}
\usepackage{tikz}
\usepackage{framed,color}
\definecolor{shadecolor}{rgb}{1,0.8,0.3}
\usepackage{fancybox}
\usepackage{caption}
\usepackage{algorithm}
\usepackage{algorithmic}
\usepackage{multicol}
\usepackage{aliascnt}
\usepackage{setspace}
\usepackage{longtable}
\allowdisplaybreaks
\usepackage{comment}

\usetikzlibrary{decorations.markings,arrows}

\newcommand{\ind}{\mathbf{1}}
\newcommand{\IAN}{\mathrm{IAN}}
\newcommand{\Mm}{\mathcal{M}^{(m)}}

\allowdisplaybreaks

\title{\textbf{An Adaptive SPRT for Multiple Treatments: Finite Expected Incorrect Allocations and Asymptotic Efficiency}}

\date{}
\vspace{5mm}
\usepackage{authblk}

\author[a]{Sampurna Kundu\footnote{\href{sampurna.kundu58@gmail.com}{sampurna.kundu58@gmail.com}}}
\author[b]{Monitirtha Dey\footnote{\href{monitirthadey3@gmail.com}{monitirthadey3@gmail.com}}}
\author[a]{Subir Kumar Bhandari\footnote{\href{subirkumar.bhandari@gmail.com}{subirkumar.bhandari@gmail.com}}}
\affil[a]{\footnotesize Indian Statistical Institute, Kolkata, India}
\affil[b]{\footnotesize Indian Statistical Institute, Bangalore, India}

\usepackage{natbib}
\setcitestyle{authoryear, open={(},close={)}}

\begin{document}

\maketitle
\theoremstyle{definition}
\newtheorem{axiom}{Axiom}
\newtheorem{remark}{Remark}
\newtheorem{corollary}{Corollary}[section]
\newtheorem{claim}[axiom]{Claim}
\newtheorem{theorem}{Theorem}[section]
\newtheorem{lemma}{Lemma}[section]
\newtheorem{test}{Test Procedure}
\newtheorem{proposition}{Proposition}
\newtheorem{assumption}[theorem]{Assumption}
\newtheorem{result}{Result}[section]

\newaliascnt{lemmaa}{theorem}
\newtheorem{lemmaa}[lemmaa]{Theorem}
\aliascntresetthe{lemmaa}
\providecommand*{\lemmaautorefname}{Lemma}
\providecommand*{\corollaryautorefname}{Corollary}
\providecommand*{\testautorefname}{Test Procedure}
\providecommand*{\theoremautorefname}{Theorem}
\providecommand*{\propositionautorefname}{Proposition}
\providecommand*{\remarkautorefname}{Remark}

\providecommand{\Unmax}{\bar{U}_{n_{max}}}



\theoremstyle{plain}
\newtheorem{exa}{Example}
\newtheorem{rem}{Remark}

\theoremstyle{definition}
\newtheorem{definition}{Definition}
\newtheorem{example}{Example}

\begin{abstract}
We propose an adaptive sequential sampling procedure for identifying the most effective treatment among $m$ competing treatments ($m>2$), each associated with one of $m$ distinct, known, continuous probability densities. The allocation mechanism is governed by streamwise likelihood comparisons and incorporates a fallback rule to ensure continued sampling whenever no stream favours the best density. To quantify the extent of erroneous sampling, we introduce the incorrect allocation number (IAN), which accounts for both allocations to inferior treatments and instances in which the stream carrying the best density fails to favour it. Under a suitable fourth-moment condition on the log-likelihood ratio statistics, we establish an explicit upper bound on the expected IAN, uniformly over the sampling horizon, thereby demonstrating that each inferior treatment receives only finitely many allocations almost surely. We also derive a closed-form approximation to the limiting expected IAN in terms of the first two moments of the log-likelihood ratio statistics. Furthermore, we embed the proposed allocation mechanism within a testing framework comprising $m-1$ simultaneous Sequential Probability Ratio Tests (SPRTs). We establish (bounds on the associated testing errors) and show that the resulting adaptive procedure attains asymptotic efficiency, in terms of the average sample number, relative to its classical counterpart. A normal location model illustrates the applicability of the theoretical results.
\end{abstract}





\section{Introduction} \label{P4:Section 1}

In a clinical trial with several competing treatments, the experimenter faces two obligations at once. The trial must identify the most effective treatment with a reliability that can be trusted, yet each patient enrolled along the way receives one of the treatments, and it is clinically unethical to expose more patient to the inferior treatment, as inferior treatment some way may be stakeful to each of the patients. A good sequential design should therefore reconcile statistical precision, sampling economy and ethical responsibility, rather than serve only one of them.

Sequential analysis, pioneered by \citet{Wald1947} through the Sequential Probability Ratio
Test (SPRT henceforth), lets the experimenter examine observations as they arrive and stop as
soon as the evidence is decisive; among all tests of the same strength, the SPRT minimizes the
average sample number (ASN henceforth) \citep{WaldWolfitz1948}. However, sampling in this context is non-adaptive: every population is observed according to a fixed scheme, even if the data have already turned strongly against it. Adaptive sequential designs relax this rigidity by letting
the allocation of each new unit depend on the information accrued so far, so that the sampling
mechanism becomes part of the statistical procedure. This idea, rooted in the bandit literature
\citep{BerryFristedt1985}, has grown into a vast body of work on response-adaptive randomization
and ethical allocation \citep{Zelen1969,WeiDurham1978,IvanovaRosenberger2000,Rosenbergeretal2001,HuRosenberger2006,BiswasBandyopadhyayBhattacharya2008}, with recent refinements for covariates, ordinal responses,
crossover structures, misclassification and interim decisions
\citep{BandyopadhyayMukherjeeBiswas2020,BiswasBhattacharyaDasS2020,DasSBhattacharyaBiswas2023,DasR2024,DasS2024}. Yet urn-type and
play-the-winner-type schemes favour the superior arm only in \emph{proportion}: the absolute
number of patients given an inferior treatment typically keeps growing with the total sample
size.

The difficulty deepens when more than two treatments compete, as is common in dose-finding and
multi-arm trials. There are then several inferior treatments to which patients may be needlessly
exposed, and the inference becomes a multiple-decision problem. Selection of the best population
\citep{Bechhofer1954,Paulson1964}, multihypothesis SPRTs
\citep{Armitage1950,Lorden1977,DragalinTartakovskyVeeravalli1999,TartakovskyNikiforovBasseville2014}, sequential design and multiple
testing with controlled sensing \citep{Chernoff1959,SongFellouris2017,TsopelakosFellouris2023},
and best-arm identification in bandits \citep{GarivierKaufmann2016,Kaufmannetal2016} are well
developed, but in most cases they aim at minimizing the expected stopping time alone, and their optimal
sampling rules typically spend a positive fraction of all observations on inferior arms. In our paper, we aim at resctricting the number of incorrect allocations to a finite number even if total sample number increases arbitrarily. Also, in course of doing that we donot compromise with asymptotic efficiency as considered in context of testing several hypotheses simultaneously.  Hence, in this context, we urged on an ideal multi-treatment adaptive procedure that should satisfy the following criteria:
\begin{itemize}
  \item the expected total number of allocations to the inferior treatments should remain finite, preferably with an explicit, computable bound;
  \item the inferential efficiency should be comparable to that of the classical SPRT, with the error probabilities controlled.
\end{itemize}

Our investigation of this problem began with two treatments. In \citet{KunduJhaBhandari2025}, we revisited
an adaptive procedure studied by \citet{Bhandari2007,Bhandari2009}, whose expected number of inferior allocations had been found to grow logarithmically with the total sample size. Also, in \citet{KunduJhaBhandari2025}, we established through a refined analysis that this number is in fact a finite random variable with all moments finite on a subset of the sample space, where the inferential decision about the hypotheses is correct (with probability tending to $1$); the allocation rule was also extended to several treatments. That analysis, however, did not provide a closed-form expression for the expected number of inferior allocations, nor did it relate the procedure to the SPRT. These gaps were addressed in
\citet{KunduJhaBhandari2026arxiv}, where we proposed a likelihood ratio--driven allocation rule for testing two
simple hypotheses, which decides the next population to be sampled from the cumulative
log-likelihood ratio of the data. We showed that the allocated observations remain independent
despite the adaptive sampling, obtained an explicit upper bound and a closed-form approximation
for the limiting expected number of inferior allocations, and, embedding the rule in an SPRT,
proved that the resulting adaptive SPRT is asymptotically as efficient as the classical SPRT in
terms of ASN. A substantial reduction in exposure to the inferior treatment was thus achieved
without sacrificing asymptotic inferential efficiency. Whether these properties persist with
more than two treatments was left open there; the present paper settles this question.

The passage from two to $m$ treatments is far from a routine generalization. We consider $m$ independent data streams, each generating i.i.d.\ observations from one of $m$
distinct, known continuous densities $f_1,\ldots,f_m$, each density being assigned to exactly
one stream through an unknown assignment; $f_1$ corresponds to the most effective treatment, and
the aim is to identify the stream that carries it. With two streams, a stream that does not favour the better density necessarily favours the other; with $m\geq 3$, this dichotomy dissolves: the stream carrying $f_1$ may be temporarily misled by any of the $m-1$ competing densities, an inferior stream may spuriously favour $f_1$, and possibly no stream
favours $f_1$ at all. The allocation rule must therefore be equipped with a safeguard against
stalling, and its analysis must contend with the fact that several streams may be sampled at a
single step, so that step numbers and stream-wise sample sizes no longer move in lock-step. We therefore propose a likelihood-based allocation rule, Method $\Mm$,
under which a new observation is allocated at each step to every stream whose log-likelihood
ratios currently favour $f_1$, together with a fallback step that samples all streams whenever
none of them does. The fallback prevents the procedure from stalling after a transient fluctuation of the likelihood, and as in this context none of the streams is preferred to the other for allocation, unit allocation is made to each of the streams.



To quantify the ethical cost of the procedure, we introduce the incorrect allocation number
(IAN), which counts not only the observations allocated to inferior streams but also the steps
at which the stream carrying $f_1$ fails to favour it. Our main contributions are as follows.
\begin{itemize}
  \item Under a fourth-moment condition on the log-likelihood ratios, the expected IAN admits an
  explicit upper bound, uniformly in the number of steps; hence every inferior stream is
  sampled only finitely often with probability one, and the limiting expected IAN is
  approximated in closed form through the means and variances of the log-likelihood ratios.
  \item Using the stream with the largest current sample size, which eventually is the stream
  carrying $f_1$, we run $m-1$ simultaneous SPRTs of $f_1$ against each competing density, and
  prove that the resulting adaptive SPRT is asymptotically as efficient as the corresponding
  classical procedure in terms of ASN, the price of ethical allocation being only a bounded
  additive term.
\end{itemize}
In this way, the proposed design brings together, in the multi-treatment setting, two goals
that are customarily pursued in isolation: inferential efficiency on a par with the SPRT
and a finite, explicitly quantifiable exposure of ethical allocation.

The remainder of the paper is organized as follows. Section \ref{P4:Section 2} introduces the framework and the allocation rule Method $\Mm$. Section \ref{P4:Section 3} develops the results on the expected number of incorrect allocations, including the explicit upper bound, and the closed-form approximation of the expected total number of incorrect allocations. Section \ref{P4:Section 4} introduces the stopping rule and the resulting adaptive SPRT, and establishes its asymptotic efficiency. Section \ref{P4:Section 5} presents an example with normal densities, and Section \ref{P4:Section 7} concludes the paper.

\section{Preliminaries} \label{P4:Section 2}

Consider $m\ (>2)$ independent data streams. For $j=1(1)m$, the $j$-th
stream generates the observation sequence $X_{1j},X_{2j},X_{3j},\ldots$, which
is i.i.d.\ with a density from the set of competing continuous densities
$\{f_1,f_2,\ldots,f_m\}$ with respect to some $\sigma$-finite measure (for m=2 considered in \citealp{KunduJhaBhandari2026arxiv}). Each density is assigned to exactly one stream, but the assignment is unknown.
Without loss of generality, $f_1$ is the best density, i.e., it corresponds to
the most effective treatment. We define the hypotheses
\[
H_j:\ f_1 \text{ corresponds to the $j$-th stream}, \qquad j=1(1)m .
\]
The hypotheses $H_1,\ldots,H_m$ are disjoint. Without loss of generality we
assume that $H_1$ is true, and also, without loss of generality, that under
$H_1$ the $j$-th stream follows $f_j$, $j=1(1)m$.

\begin{remark} \label{P4:Remark 1}
The second assumption is only a labelling convention. Under $H_1$, the inferior
streams $2,\ldots,m$ carry the densities $f_2,\ldots,f_m$ in some order; since
the allocation rule of Section \ref{P4:Section 2.2} depends only on whether a stream
favours $f_1$, and never distinguishes among $f_2,\ldots,f_m$, the inferior
densities may be relabelled so that stream $j$ follows $f_j$. As in
\citet[Remark~2]{KunduJhaBhandari2026arxiv}, declaring one of the densities to be the best
imposes no restriction on the general set-up, and the procedure treats all the
streams symmetrically.
\end{remark}

Throughout, $n$ denotes the step number and $N_{j,n}$ denotes the number of
observations collected from the $j$-th stream before step $n$. An allocation to
stream $j$ reveals the next observation of that stream. As a consequence,
$N_{j,1}=0$ for all $j=1(1)m$, and the observations collected from stream $j$
before step $n$ are $X_{1j},\ldots,X_{N_{j,n}j}$, i.e., the first $N_{j,n}$
terms of the sequence of stream $j$.

\subsection{Log-likelihood ratios and preference events} \label{P4:Section 2.1}

\begin{definition}[Log-likelihood ratios] \label{P4:Definition 1}
For $k,l\in\{1,\ldots,m\}$, $k\neq l$, $j=1(1)m$ and $i\ge1$, let
\[
Z_i^{(j)}(k,l)=\log\frac{f_k(X_{ij})}{f_l(X_{ij})}.
\]
For $r\ge1$, define
\[
L^{(r)}(k,l;j)=\sum_{i=1}^{r}\log\frac{f_k(X_{ij})}{f_l(X_{ij})}
=\sum_{i=1}^{r}Z_i^{(j)}(k,l),
\qquad L^{(0)}(k,l;j)=0,
\]
and write $L_n(k,l;j)=L^{(N_{j,n})}(k,l;j)$ for the log-likelihood ratio based
on all data collected from stream $j$ before step $n$.
\end{definition}

\begin{definition}[Preference events] \label{P4:Definition 2}
For $j,k\in\{1,\ldots,m\}$, define
\[
\{M_j(n)=k\}=\bigcap_{l\neq k}\big\{L_n(k,l;j)>0\big\},
\]
i.e., at step $n$, in stream $j$, the $k$-th density has the highest
log-likelihood value.
\end{definition}

Since the densities are continuous, the log-likelihood ratios are continuous,
and the occurrence of an equality has probability $0$ (any such occurrence is
settled by randomization). Hence, for $N_{j,n}\ge1$, exactly one of the events
$\{M_j(n)=k\}$, $k=1(1)m$, occurs almost surely, and
\begin{equation} \label{P4:Equation 1}
\{M_j(n)\neq1\}=\bigcup_{k=2}^{m}\{M_j(n)=k\}\qquad\text{(disjoint union)}.
\end{equation}
When $N_{j,n}=0$, no density is favoured, and we adopt the convention
$M_j(n)\neq1$.

\begin{definition}[Fallback event] \label{P4:Definition 3}
\[
E_n=\bigcap_{j=1}^{m}\{M_j(n)\neq1\}
=\bigcap_{j=1}^{m}\bigcup_{k=2}^{m}\{M_j(n)=k\},
\]
i.e., at step $n$, no stream favours the density $f_1$.
\end{definition}

\subsection{\texorpdfstring{Adaptive allocation rule (Method $\Mm$)}{Adaptive allocation rule}} \label{P4:Section 2.2}

At step $n$, using the data collected so far, the allocation is made as
follows.
\begin{enumerate}[label=(\roman*)]
  \item For every $j=1(1)m$, one new sample is allocated to stream $j$ if
        $M_j(n)=1$.
  \item If $M_j(n)\neq1$ for all $j=1(1)m$, i.e., on $E_n$, one unit sample is allocated to each of the streams $1,2,\ldots,m$.
\end{enumerate}
Thus stream $j$ receives a sample at step $n$ if and only if
$\{M_j(n)=1\}\cup E_n$ occurs. By the convention above, $E_1$ always occurs, so at the first step each stream receives one sample, and $N_{j,n}\ge1$ for all $j=1(1)m$ and all $n\ge2$.

At each step at most one allocation is made to each stream, while more than one allocation may be made at a single step. Hence,
\[
N_{j,n+1}\le n\quad\forall\,j=1(1)m,
\qquad\text{and}\qquad
\sum_{j=1}^{m}N_{j,n+1}\ge n .
\]

\begin{theorem} \label{P4:Theorem 2.1}
At step $n$, the samples collected from the $m$ streams are respectively
\[
\big(X_{11},\ldots,X_{N_{1,n}1}\big),\ \big(X_{12},\ldots,X_{N_{2,n}2}\big),\
\ldots,\ \big(X_{1m},\ldots,X_{N_{m,n}m}\big).
\]
The collected samples together are independent, and, for each $j=1(1)m$, the observations collected from stream $j$ are i.i.d.
\end{theorem}

\begin{proof}
The argument is that of \citet[Theorem 2.1]{KunduJhaBhandari2026arxiv}. Record the
allocations made in steps $1,\ldots,n-1$ as an ordered sequence of stream
labels in $\{1,\ldots,m\}$, in which label $j$ occurs $N_{j,n}$ times (when
several streams are sampled at the same step, their labels are recorded in
increasing order). This sequence is constructed according to the allocation
rule. Replacing the $i$-th occurrence of label $j$ by $X_{ij}$, we obtain the
collected data as an ordered sequence whose elements are values of independent
observations from the respective streams. Writing $f_{(j)}$ for the density of
stream $j$ (so that $f_{(j)}=f_j$ under $H_1$), the joint density of the ordered
sequence is
\[
f\big(\text{ordered sequence of the collected observations}\big)
=\prod_{j=1}^{m}\prod_{i=1}^{N_{j,n}}f_{(j)}(X_{ij}),
\]
which factorizes over the streams and over the observations within each
stream.
\end{proof}

\section{Main results} \label{P4:Section 3}

We aim to allocate the samples to the stream carrying the best density $f_1$.

\subsection{Probabilities of incorrect allocation} \label{P4:Section 3.1}

Under $H_1$, the only correct action at any step is to allocate a sample to
stream $1$ and to no other stream. Let $PI_{j,n}$ denote the probability of an
incorrect allocation in the context of stream $j$ at step $n$, under $H_1$.

\paragraph{Streams $j=2(1)m$.} Allocating a new sample to stream $j$ is an
error. Stream $j$ is sampled either through $\{M_j(n)=1\}$ or through $E_n$,
and these two events are disjoint since $E_n\subseteq\{M_j(n)\neq1\}$. Hence
\begin{equation} \label{P4:Equation 2}
PI_{j,n}=P\big[M_j(n)=1\big]+P\big[E_n\big],
\qquad
P\big[M_j(n)=1\big]=P\Big[\bigcap_{l\neq1}\big\{L_n(1,l;j)>0\big\}\Big].
\end{equation}

\paragraph{Stream $1$.} The error in the context of stream $1$ is that the density $f_1$ is not favoured in it. This occurs exactly when $M_1(n)\neq1$:
\begin{equation} \label{P4:Equation 3}
PI_{1,n}=P\big[M_1(n)\neq1\big].
\end{equation}

\begin{remark} \label{P4:Remark 2}
In \eqref{P4:Equation 2}, the event $\{M_j(n)=1\}$ is an intersection over
$l\neq1$. The fallback event $E_n$ is an intersection over all streams
$j=1(1)m$, including stream $1$. When the fallback occurs, no stream favours
the density $f_1$, and each of the $m$ streams receives a sample. The
allocation to stream $1$ is correct, while the $m-1$ allocations to the
inferior streams $2,\ldots,m$ are incorrect; this is the origin of the
coefficient $m-1$ of $P[E_n]$ in \eqref{P4:Equation 4}.
\end{remark}

\subsection{The total number of incorrect allocations} \label{P4:Section 3.2}

Let $\IAN_n$ denote the number of incorrect allocations in steps $1,\ldots,n$,
considering all the streams and all the densities:
\[
\IAN_n=\sum_{t=1}^{n}\Big[\ind\{M_1(t)\neq1\}
+\sum_{j=2}^{m}\ind\big(\{M_j(t)=1\}\cup E_t\big)\Big].
\]
The incorrect allocation number (IAN) is considered to be a measure of the
number of all unethical allocations. Since $\IAN_n$ is non-decreasing in $n$, the
limit $\IAN_\infty=\lim_{n\to\infty}\IAN_n$ exists in $[0,\infty]$.

\begin{proposition} \label{P4:Proposition 1}
Under $H_1$, for every $n$, the expected total number of incorrect allocations
is,
\begin{equation} \label{P4:Equation 4}
E\big(\IAN_n\big)=\sum_{t=1}^{n}\sum_{j=1}^{m}PI_{j,t}
=\sum_{t=1}^{n}\Big\{P\big[M_1(t)\neq1\big]
+\sum_{j=2}^{m}P\big[M_j(t)=1\big]+(m-1)\,P\big[E_t\big]\Big\}.
\end{equation}
Consequently,
\begin{equation} \label{P4:Equation 5}
E\big(\IAN_n\big)\le\sum_{t=1}^{\infty}\sum_{j=1}^{m}PI_{j,t}
=A_1^*+A_2^*+A_3^*,
\end{equation}
where
\begin{align*}
A_1^*&=\sum_{t=1}^{\infty}P\big[M_1(t)\neq1\big]
=\sum_{k=2}^{m}A^*_{1,k},
\qquad A^*_{1,k}=\sum_{t=1}^{\infty}P\big[M_1(t)=k\big],\\
A_2^*&=\sum_{j=2}^{m}\sum_{t=1}^{\infty}P\big[M_j(t)=1\big]
=\sum_{j=2}^{m}A^*_{2,j},
\qquad A^*_{2,j}=\sum_{t=1}^{\infty}P\big[M_j(t)=1\big],\\
A_3^*&=(m-1)\sum_{t=1}^{\infty}P\big[E_t\big]
=(m-1)\sum_{t=1}^{\infty}P\Big[\bigcap_{j=1}^{m}\bigcup_{k=2}^{m}\{M_j(t)=k\}\Big].
\end{align*}
Moreover, $\lim_{n\to\infty}E(\IAN_n)=E(\IAN_\infty)=A_1^*+A_2^*+A_3^*$.
\end{proposition}

\begin{proof}
Since $\{M_j(t)=1\}$ and $E_t$ are disjoint,
$$E\big[\ind(\{M_j(t)=1\}\cup E_t)\big]=P[M_j(t)=1]+P[E_t]=PI_{j,t} \text{ for }
j=2(1)m.$$
Also, $E\big[\ind\{M_1(t)\neq1\}\big]=PI_{1,t}$.

Taking expectations in the definition of $\IAN_n$ gives \eqref{P4:Equation 4}. The terms are non-negative, which gives \eqref{P4:Equation 5}; the expressions of $A_1^*$ and $A_3^*$ follow from \eqref{P4:Equation 1} and Definition \ref{P4:Definition 3}, the interchange of the summations over $t$ and over $k$ or $j$ being justified by non-negativity. The last statement follows from the monotone convergence theorem.
\end{proof}

In Section \ref{P4:Section 3.4} we derive upper bounds for the three sums $A_1^*$, $A_2^*$ and $A_3^*$, using the log-likelihood ratios of Definition \ref{P4:Definition 1}, to which the moment bounds and the normal approximation of \citet{KunduJhaBhandari2026arxiv} apply.

\subsection{Notation} \label{P4:Section 3.3}

Without loss of generality, under $H_1$, $X_{ij}\sim f_j$. We write
\[
\eta^{(j)}_{kl}=E\big[Z_i^{(j)}(k,l)\big],
\qquad
\sigma^{(j)}_{kl}=\sqrt{\operatorname{Var}\big[Z_i^{(j)}(k,l)\big]}
\]
and define the centred variables
\[
W_i^{(j)}(k,l)=Z_i^{(j)}(k,l)-\eta^{(j)}_{kl},
\qquad
\mu^{(j)}_{4,kl}=E\Big[\big\{W_i^{(j)}(k,l)\big\}^4\Big],
\]
which hold for all $i$.

By Theorem \ref{P4:Theorem 2.1}, for fixed $j,k,l$, the $Z_i^{(j)}(k,l)$, $i\ge1$, are i.i.d., and so are the $W_i^{(j)}(k,l)$, which have mean $0$ and variance $\sigma^{(j)2}_{kl}$.


\begin{remark} \label{P4:Remark 3}
    By the positivity of the Kullback-Leibler distance, $E_{X \sim f_1}(\log \frac{f_1(X)}{f_2(X)})$, whenever $f_1$ and $f_2$ are two densities which are unequal at a subset of non-zero measure. We use this result few times and observe that $\eta^{(j)}_{kl} < 0$, for $l=j$ for all $k \neq j$.
\end{remark}

\subsection{\texorpdfstring{Upper bounds for $A_1^*$, $A_2^*$ and $A_3^*$}{Upper bounds for A1*, A2* and A3*}} \label{P4:Section 3.4}

\paragraph{The term $A_1^*$.} By Proposition \ref{P4:Proposition 1}, $A_1^*=\sum_{k=2}^{m}A^*_{1,k}$, where, by Definitions \ref{P4:Definition 1} and \ref{P4:Definition 2},
\begin{align}
A^*_{1,k}
&=\sum_{t=1}^{\infty}P\big[M_1(t)=k\big]\nonumber\\
&=\sum_{t=1}^{\infty}P\Big[\bigcap_{l\neq k}\big\{L_t(k,l;1)>0\big\}\Big]\nonumber\\
&=\sum_{t=1}^{\infty}P\Big[\min_{l\neq k}\Big\{\sum_{i=1}^{N_{1,t}}Z_i^{(1)}(k,l)\Big\}>0\Big] \label{P4:Equation 6} \\
&=\sum_{t=1}^{\infty}P\Big[\min_{l\neq k}\Big\{\sum_{i=1}^{t}Z_i^{(1)}(k,l)\Big\}>0\Big] \label{P4:Equation 7}\\
&\le\sum_{t=1}^{\infty}P\Big[\sum_{i=1}^{t}Z_i^{(1)}(k,1)>0\Big]. \label{P4:Equation 8}
\end{align}
The justification of equality of \eqref{P4:Equation 6} and \eqref{P4:Equation 7} is that if $N_{1,t+1} = N_{1,t}$, then effectively, allocation probability to stream $1$ at step $t$ is $0$. Hence, incorrect allocation probability is also $0$ which implies respective terms in $A_1^*$ and $A_{1,k}^*$ are all $0$. This justifies all the effective terms in the summations in the expression \eqref{P4:Equation 6} are for all distinct values of $N_{1,t}$. This implies equality of expressions \eqref{P4:Equation 6} and \eqref{P4:Equation 7}.

The inequality holds because, for any events $A_1,\ldots,A_s$,
$P\big[\bigcap_{i=1}^{s}A_i\big]\le\min_{1\le i\le s}P(A_i)\le P(A_{i_0})$ for every $i_0$; here we retain the comparison with $l=1$, i.e., with the true density $f_1$ of stream~$1$, whose mean $\eta^{(1)}_{k1}$ is negative by Remark \ref{P4:Remark 3}. We expect the difference in the numerical values of the
two sides of \eqref{P4:Equation 8} not to be significant, which is to be verified by extensive simulations of the respective cases for $E(\IAN_n)$ and as also with $k \neq 1$, $\eta^{(1)}_{kl}$ takes a minimum value when $l=1$.

Hence,
\begin{equation} \label{P4:Equation 9}
A^*_{1,k}\le\sum_{t=1}^{\infty}P\Big[\sum_{i=1}^{t}W_i^{(1)}(k,1)>-t\,\eta^{(1)}_{k1}\Big],
\qquad\eta^{(1)}_{k1}<0,\quad k=2(1)m .
\end{equation}

\paragraph{The term $A_2^*$.} By Proposition \ref{P4:Proposition 1},
$A_2^*=\sum_{j=2}^{m}A^*_{2,j}$, where
\begin{align} \label{P4:Equation 10}
A^*_{2,j}
&=\sum_{t=1}^{\infty}P\big[M_j(t)=1\big]\nonumber\\
&=\sum_{t=1}^{\infty}P\Big[\bigcap_{l\neq1}\Big\{\sum_{i=1}^{N_{j,t}}Z_i^{(j)}(1,l)>0\Big\}\Big]\nonumber\\
&=\sum_{t=1}^{\infty}P\Big[\bigcap_{l\neq1}\Big\{\sum_{i=1}^{t}Z_i^{(j)}(1,l)>0\Big\}\Big] [\text{justified by the same reason as for equality of (6) and (7)}] \nonumber\\
&\le\sum_{t=1}^{\infty}P\Big[\sum_{i=1}^{t}Z_i^{(j)}(1,j)>0\Big],
\end{align}
where, for the same reason as above, we retain the comparison with $l=j$, i.e.,
with the true density $f_j$ of stream $j$, whose mean $\eta^{(j)}_{1j}$ is
negative by Remark \ref{P4:Remark 3}. As before, we expect the difference in the
numerical values of the two sides of \eqref{P4:Equation 10} not to be significant,
which is to be verified by extensive simulations of the respective cases for
$E(\IAN_n)$ and as also with $l \neq 1$, $\eta^{(j)}_{1l}$ takes a minimum value when $l=j$.

Hence,
\begin{equation} \label{P4:Equation 11}
A^*_{2,j}\le\sum_{t=1}^{\infty}P\Big[\sum_{i=1}^{t}W_i^{(j)}(1,j)>-t\,\eta^{(j)}_{1j}\Big],
\qquad\eta^{(j)}_{1j}<0,\quad j=2(1)m .
\end{equation}

\paragraph{The term $A_3^*$.} By Definition \ref{P4:Definition 3}, the fallback event
$E_t$ requires, in particular, that stream $1$ does not favour $f_1$, i.e.,
$E_t\subseteq\{M_1(t)\neq1\}=\bigcup_{k=2}^{m}\{M_1(t)=k\}$. Hence
\begin{align}
A_3^*&=(m-1)\sum_{t=1}^{\infty}P\Big[\bigcap_{j=1}^{m}\bigcup_{k=2}^{m}\{M_j(t)=k\}\Big]
\le(m-1)\sum_{t=1}^{\infty}P\Big[\bigcup_{k=2}^{m}\{M_1(t)=k\}\Big]
\nonumber\\
&=(m-1)\sum_{t=1}^{\infty}\sum_{k=2}^{m}P\big[M_1(t)=k\big]
=(m-1)\sum_{k=2}^{m}\sum_{t=1}^{\infty}P\big[M_1(t)=k\big]
=(m-1)\,A_1^*,
\label{P4:Equation 12}
\end{align}
where the first equality in the beginning of line \eqref{P4:Equation 12} uses that the events
$\{M_1(t)=k\}$, $k=2(1)m$, are disjoint, and the
interchange of the summations is justified by non-negativity.

\begin{proposition} \label{P4:Proposition 2}
Under $H_1$, for every $n$,
\begin{equation} \label{P4:Equation 13}
E\big(\IAN_n\big)\le m\,A_1^*+A_2^*
=m\sum_{k=2}^{m}A^*_{1,k}+\sum_{j=2}^{m}A^*_{2,j}.
\end{equation}
\end{proposition}

\begin{proof}
By \eqref{P4:Equation 5} and \eqref{P4:Equation 12},
$E(\IAN_n)\le A_1^*+A_2^*+A_3^*\le A_1^*+A_2^*+(m-1)A_1^*=mA_1^*+A_2^*$.
\end{proof}

\subsection{An upper bound for the expected total number of incorrect allocations} \label{P4:Section 3.5}

\begin{assumption} \label{P4:Assumption 3.1}
The fourth moments $\mu^{(j)}_{4,kl}=E\big[\{W_i^{(j)}(k,l)\}^4\big]$ are
finite for all $j=1(1)m$ and all $k,l=1(1)m$, $l\neq k$.
\end{assumption}

\begin{lemma}[Upper bound for the expected total number of incorrect allocations] \label{P4:Lemma 3.1}
Under Assumption \ref{P4:Assumption 3.1}, for every $n$,
\begin{align*}
E\big(\IAN_n\big)\le N_2^{*}:=\;&
m\sum_{k=2}^{m}\Big[\frac{\pi^2}{2}\,
\frac{\sigma^{(1)4}_{k1}}{\eta^{(1)4}_{k1}}
+\zeta(3)\,\frac{\big(\mu^{(1)}_{4,k1}-3\sigma^{(1)4}_{k1}\big)^+}{\eta^{(1)4}_{k1}}\Big]\\
&+\sum_{j=2}^{m}\Big[\frac{\pi^2}{2}\,
\frac{\sigma^{(j)4}_{1j}}{\eta^{(j)4}_{1j}}
+\zeta(3)\,\frac{\big(\mu^{(j)}_{4,1j}-3\sigma^{(j)4}_{1j}\big)^+}{\eta^{(j)4}_{1j}}\Big],
\end{align*}
where $\zeta(3)=\sum_{i=1}^{\infty}i^{-3}\approx1.202$ and $a^+=\max\{a,0\}$.
Consequently, $\lim_{n\to\infty}E(\IAN_n)$ exists and is at most
$N_2^{*}<\infty$.
\end{lemma}

\begin{proof}
Since the $W_i^{(j)}(k,l)$ are i.i.d.\ with mean zero, all cross terms in the
fourth power with an unpaired index vanish, and
\begin{align*}
E\Big[\Big\{\sum_{i=1}^{t}W_i^{(j)}(k,l)\Big\}^4\Big]
&=\sum_{i}E\Big[\big\{W_i^{(j)}(k,l)\big\}^4\Big]
+6\sum_{i<i'}E\Big[\big\{W_i^{(j)}(k,l)\big\}^2\Big]
E\Big[\big\{W_{i'}^{(j)}(k,l)\big\}^2\Big]\\
&=t\,\mu^{(j)}_{4,kl}+3t(t-1)\,\sigma^{(j)4}_{kl}
=3t^2\sigma^{(j)4}_{kl}+t\big(\mu^{(j)}_{4,kl}-3\sigma^{(j)4}_{kl}\big)\\
&\le3t^2\sigma^{(j)4}_{kl}+t\big(\mu^{(j)}_{4,kl}-3\sigma^{(j)4}_{kl}\big)^+,
\qquad j=1(1)m,\ l\neq k=1(1)m .
\end{align*}
Now, by \eqref{P4:Equation 9}, since $-t\eta^{(1)}_{k1}>0$ for all $k \neq 1$, applying Markov's inequality,
\begin{align*}
A_1^*=\sum_{k=2}^{m}A^*_{1,k}
&\le\sum_{k=2}^{m}\sum_{t=1}^{\infty}
P\Big[\sum_{i=1}^{t}W_i^{(1)}(k,1)>-t\,\eta^{(1)}_{k1}\Big]
\le\sum_{k=2}^{m}\sum_{t=1}^{\infty}
\frac{E\Big[\Big\{\sum_{i=1}^{t}W_i^{(1)}(k,1)\Big\}^4\Big]}{\big(t\,\eta^{(1)}_{k1}\big)^4}\\
&\le\sum_{k=2}^{m}\sum_{t=1}^{\infty}\bigg[
\frac{3\sigma^{(1)4}_{k1}}{\eta^{(1)4}_{k1}}\,\frac{1}{t^2}
+\frac{\big(\mu^{(1)}_{4,k1}-3\sigma^{(1)4}_{k1}\big)^+}{\eta^{(1)4}_{k1}}\,\frac{1}{t^3}\bigg]\\
&=\sum_{k=2}^{m}\Big[\frac{\pi^2}{2}\,\frac{\sigma^{(1)4}_{k1}}{\eta^{(1)4}_{k1}}
+\zeta(3)\,\frac{\big(\mu^{(1)}_{4,k1}-3\sigma^{(1)4}_{k1}\big)^+}{\eta^{(1)4}_{k1}}\Big],
\end{align*}
since $\sum_{t\ge1}t^{-2}=\pi^2/6$ and $\sum_{t\ge1}t^{-3}=\zeta(3)$.
Similarly, by \eqref{P4:Equation 11}, since $-t\eta^{(j)}_{1j}>0$ for all $j \neq 1$, applying Markov's inequality,
\begin{align*}
A_2^*=\sum_{j=2}^{m}A^*_{2,j}
&\le\sum_{j=2}^{m}\sum_{t=1}^{\infty}
P\Big[\sum_{i=1}^{t}W_i^{(j)}(1,j)>-t\,\eta^{(j)}_{1j}\Big]
\le\sum_{j=2}^{m}\sum_{t=1}^{\infty}
\frac{E\Big[\Big\{\sum_{i=1}^{t}W_i^{(j)}(1,j)\Big\}^4\Big]}{\big(t\,\eta^{(j)}_{1j}\big)^4}\\
&\le\sum_{j=2}^{m}\sum_{t=1}^{\infty}\bigg[
\frac{3\sigma^{(j)4}_{1j}}{\eta^{(j)4}_{1j}}\,\frac{1}{t^2}
+\frac{\big(\mu^{(j)}_{4,1j}-3\sigma^{(j)4}_{1j}\big)^+}{\eta^{(j)4}_{1j}}\,\frac{1}{t^3}\bigg]\\
&=\sum_{j=2}^{m}\Big[\frac{\pi^2}{2}\,\frac{\sigma^{(j)4}_{1j}}{\eta^{(j)4}_{1j}}
+\zeta(3)\,\frac{\big(\mu^{(j)}_{4,1j}-3\sigma^{(j)4}_{1j}\big)^+}{\eta^{(j)4}_{1j}}\Big].
\end{align*}
Substituting these two bounds into \eqref{P4:Equation 13} gives
$E(\IAN_n)\le N_2^{*}$. Since $\IAN_n$ is non-decreasing in $n$, $E(\IAN_n)$ is non-decreasing and bounded by $N_2^{*}$. Hence its limit exists and does not exceed $N_2^{*}$.
\end{proof}

\begin{remark} \label{P4:Remark 4}
As in \citet[Remark~5]{KunduJhaBhandari2026arxiv}, $E(\IAN_n)$ increases to a finite quantity as $n\to\infty$. Hence, by the monotone convergence theorem, $E\big(\lim_{n\to\infty}\IAN_n\big)=\lim_{n\to\infty}E(\IAN_n)<\infty$, which implies that $\IAN_\infty=\lim_{n\to\infty}\IAN_n<\infty$ with probability $1$. In particular, with probability $1$, the total number of incorrect allocations to each of the stream separately remains uniformly bounded, even if the total sample number tends to infinity.
\end{remark}

\subsection{\texorpdfstring{Normal approximation and the closed-form approximation $N_1^{*}$}{Normal approximation and the closed-form approximation N1*}} \label{P4:Section 3.6}

\begin{remark}[Normal approximation of the terms] \label{P4:Remark 5}
Each term on the right-hand sides of \eqref{P4:Equation 9} and \eqref{P4:Equation 11} is the value of the distribution function of a standardized sum of i.i.d.\ log-likelihood ratios, at a point moving to $-\infty$. Write
\[
c^{(1)}_{k}=-\frac{\eta^{(1)}_{k1}}{\sigma^{(1)}_{k1}}>0,
\qquad
c^{(j)}_{1}=-\frac{\eta^{(j)}_{1j}}{\sigma^{(j)}_{1j}}>0 .
\]
Exactly as in \citet[Section~3.2.1]{KunduJhaBhandari2026arxiv}, since the underlying
densities are continuous, the strong non-lattice condition holds, and under
finiteness of the moments up to order $r_0$ the Edgeworth expansion
\citep[Ch.~XVI, Sec.~4, Thm.~3]{Feller1971} gives that, (at the moving points
$c^{(1)}_{k}\sqrt t\to\infty$ and $c^{(j)}_{1}\sqrt t\to\infty$), the correction terms of the form $\phi(c\sqrt t)\times(\text{a polynomial in }\sqrt t)$ are exponentially small. Consequently, replacing each relevant probability in \eqref{P4:Equation 9} and \eqref{P4:Equation 11} by the corresponding value of the standard normal distribution function changes the bound only by a small, bounded amount. Hence, from \eqref{P4:Equation 13}, \eqref{P4:Equation 9} and \eqref{P4:Equation 11}, for all $n$,
\begin{equation} \label{P4:Equation 14}
E\big(\IAN_n\big)\leq
m\sum_{k=2}^{m}\sum_{t=1}^{\infty}
\Phi\Big(\frac{\eta^{(1)}_{k1}}{\sigma^{(1)}_{k1}}\sqrt t\Big)
+\sum_{j=2}^{m}\sum_{t=1}^{\infty}
\Phi\Big(\frac{\eta^{(j)}_{1j}}{\sigma^{(j)}_{1j}}\sqrt t\Big)<\infty .
\end{equation}
The bound $E(\IAN_n)\le N_2^{*}$ of Lemma \ref{P4:Lemma 3.1}, in contrast, holds
without any normal approximation.
\end{remark}

\begin{theorem}[Closed-form approximation of the limiting expected total number of incorrect allocations] \label{P4:Theorem 3.2}
The expected total number of incorrect allocations under the proposed adaptive rule (and under the assumptions of Sections \ref{P4:Section 2} and \ref{P4:Section 3}) satisfies
\[
\lim_{n\to\infty}E\big(\IAN_n\big)\approx N_1^{*}
:=\frac12\bigg[m\sum_{k=2}^{m}\frac{\sigma^{(1)2}_{k1}}{\eta^{(1)2}_{k1}}
+\sum_{j=2}^{m}\frac{\sigma^{(j)2}_{1j}}{\eta^{(j)2}_{1j}}\bigg].
\]
In this way $N_1^{*}$ is a finite constant that depends only on the first two
moments of the log-likelihood ratio statistics.
\end{theorem}

\begin{proof}
Starting from \eqref{P4:Equation 14} and applying the normal approximation to the tail probabilities (Remark \ref{P4:Remark 5}),
\begin{align*}
\lim_{n\to\infty}E\big(\IAN_n\big)
&\approx m\sum_{k=2}^{m}\sum_{t=1}^{\infty}
\Phi\Big(\frac{\eta^{(1)}_{k1}}{\sigma^{(1)}_{k1}}\sqrt t\Big)
+\sum_{j=2}^{m}\sum_{t=1}^{\infty}
\Phi\Big(\frac{\eta^{(j)}_{1j}}{\sigma^{(j)}_{1j}}\sqrt t\Big)\\
&\approx m\sum_{k=2}^{m}\int_{-\infty}^{0}
\Phi\Big(\frac{\eta^{(1)}_{k1}}{\sigma^{(1)}_{k1}}\sqrt{-u}\Big)\,du
+\sum_{j=2}^{m}\int_{-\infty}^{0}
\Phi\Big(\frac{\eta^{(j)}_{1j}}{\sigma^{(j)}_{1j}}\sqrt{-u}\Big)\,du\\
&=m\sum_{k=2}^{m}\frac12\,\frac{\sigma^{(1)2}_{k1}}{\eta^{(1)2}_{k1}}
+\sum_{j=2}^{m}\frac12\,\frac{\sigma^{(j)2}_{1j}}{\eta^{(j)2}_{1j}}
\qquad\text{[using integration by parts]}\\
&=\frac12\bigg[m\sum_{k=2}^{m}\frac{\sigma^{(1)2}_{k1}}{\eta^{(1)2}_{k1}}
+\sum_{j=2}^{m}\frac{\sigma^{(j)2}_{1j}}{\eta^{(j)2}_{1j}}\bigg]=N_1^{*}.
\end{align*}
Indeed, for $c>0$, substituting $s=-u$ and integrating by parts,
\[
\int_{-\infty}^{0}\Phi\big(-c\sqrt{-u}\big)\,du
=\Big[s\,\Phi\big(-c\sqrt s\big)\Big]_0^{\infty}
+\frac{c}{2}\int_0^{\infty}\sqrt s\,\phi\big(c\sqrt s\big)\,ds
=\frac{1}{c^2}\int_0^{\infty}v^2\phi(v)\,dv=\frac{1}{2c^2},
\]
and we take respectively $c=c^{(1)}_{k}=-\eta^{(1)}_{k1}/\sigma^{(1)}_{k1}$ and
$c=c^{(j)}_{1}=-\eta^{(j)}_{1j}/\sigma^{(j)}_{1j}$ in the above two integral contexts for $\lim_{n\to\infty}E(\IAN_n)$. This gives the approximate value of the expected total number of incorrect allocations for large $n$.
\end{proof}

\begin{remark} \label{P4:Remark 6}
As in \citet[Remark~4]{KunduJhaBhandari2026arxiv}, the result for the Edgeworth expansion holds for large values of $t$. However, the contribution of small values of $t$ is small for practically all purposes; this is to be verified in the simulation study.
\end{remark}

\section{Stopping rule and the adaptive SPRT} \label{P4:Section 4}

So far, we have studied the allocation rule (Method $\Mm$) alone, which
determines from which streams each observation is drawn; the results of
Section \ref{P4:Section 3} depend only on this rule. We now introduce the stopping
rule, which determines when sampling terminates and which stream is selected
as the one carrying the best density. Together, these two components
constitute the proposed adaptive SPRT rule.

\subsection{\texorpdfstring{The $U$-data stream}{The U-data stream}} \label{P4:Section 4.1}

At step $n$, let $U_1,U_2,\ldots,U_{n_{\max}}$ denote the observations of the
stream with the largest number of observations,
$n_{\max}=\max_{1\le j\le m}N_{j,n}$ (ties being broken at random), and let
$J$ denote the index of that stream. All the SPRTs below are run with the data
$U_1,U_2,U_3,\ldots$, which is the largest trail of the data among all
streams. By Remark \ref{P4:Remark 4}, under $H_1$ all but finitely many of the
samples are allocated to stream~$1$; hence, under this assumption, for large
$n$, $J=1$, and the $U$-data stream consists of observations from $f_1$,
except for finitely many.

\subsection{\texorpdfstring{The $(m-1)$ SPRTs}{The (m-1) SPRTs}} \label{P4:Section 4.2}

With the data $U_1,U_2,\ldots,U_{n_{\max}}$, we consider the following
$(m-1)$ SPRTs \citep{Wald1947}:
\[
K_1:\ U_i\sim f_1\qquad\text{versus}\qquad K_j:\ U_i\sim f_j,
\qquad j=2(1)m .
\]
If $U_i\not\sim f_1$, then $U_i$ follows one of $f_2,\ldots,f_m$, so the
alternatives $K_2,\ldots,K_m$ together cover all the possibilities. Note that
the index $j$ of $K_j$ refers to a competing density for the $U$-data.

For a hypothesis $K$, let $P_K$ denote probability computed under $K$. For the
$j$-th SPRT, the Type-I and Type-II error probabilities are
\[
\alpha_j=P_{K_1}\big(K_1\text{ is rejected in the $j$-th SPRT}\big),
\qquad
\beta_j=P_{K_j}\big(K_1\text{ is accepted in the $j$-th SPRT}\big),
\]
and we take $\alpha_j=\beta_j=\alpha=\beta$ for all $j=2(1)m$. Let
\[
a\approx\log\Big(\frac{1-\beta}{\alpha}\Big),
\qquad
b\approx\log\Big(\frac{\beta}{1-\alpha}\Big),
\qquad
\Lambda_j(r)=\sum_{i=1}^{r}\log\frac{f_j(U_i)}{f_1(U_i)} .
\]
At each step, with the current $U$-data $U_1,\ldots,U_{n_{\max}}$, the
$j$-th SPRT ($j=2(1)m$)
\begin{itemize}
  \item continues sampling while $b<\Lambda_j(n_{\max})<a$;
  \item stops in favour of $K_j$ (i.e., rejects $K_1$) if
        $\Lambda_j(n_{\max})\ge a$;
  \item stops in favour of $K_1$ if $\Lambda_j(n_{\max})\le b$.
\end{itemize}

\paragraph{Stopping time.} Let $SN_j$ denote the sample number at the stopping point of the $j$-th SPRT. All the $(m-1)$ SPRTs are run simultaneously with $U_1,U_2,\ldots$,
and stop at
\[
\tau=\max_{2\le j\le m}SN_j .
\]

\subsection{Probability of incorrect selection and average sample numbers} \label{P4:Section 4.3}

Our goal is to select the stream corresponding to the density $f_1$, which has been assumed to be the best density without loss of generality. Also, without loss of generality, we assume that the best density is attached to stream $j$, with $j=1$. Hence, we define the following hypotheses:
\[
\mathcal H_0:\ \text{density $f_1$ corresponds to stream $1$}
\qquad\text{versus}\qquad
\mathcal H_1:\ \mathcal H_0\text{ is false},
\]

Our testing procedure depends on the test statistics $\Lambda_j$ and on the stopping criteria of the above $(m-1)$ SPRTs. We define the critical region:
\[
\mathcal C=\bigcup_{j=2}^{m}\big\{K_1\text{ is rejected in the $j$-th SPRT}\big\},
\]
i.e., $\mathcal C$ occurs if and only if $K_1$ is rejected in at least one of the
$(m-1)$ SPRTs. If $\mathcal C$ does not occur, we accept $\mathcal H_0$.

Now we evaluate the performance of the procedure in the context of
$\mathcal H_0$ versus $\mathcal H_1$.

\paragraph{Type-I error.} A Type-I error occurs if $\mathcal H_0$ is rejected
when $\mathcal H_0$ is true. By the union bound,
\begin{equation} \label{P4:Equation 15}
P(\text{Type-I error})=P\big(\mathcal C\big)
\le\sum_{j=2}^{m}P\big(K_1\text{ is rejected in the $j$-th SPRT}\big)
=(m-1)\,\alpha .
\end{equation}
Note that, no independence among the $(m-1)$ SPRTs is required, which is important since
all of them use the same data $U_1,U_2,\ldots$.

\paragraph{Type-II error.} A Type-II error occurs if $\mathcal H_0$ is
accepted when $\mathcal H_1$ is true. The hypothesis $\mathcal H_1$ is
composite, $\mathcal H_1=K_2\cup\cdots\cup K_m$, and accepting
$\mathcal H_0$ requires $K_1$ to be accepted in all the $(m-1)$ SPRTs, in
particular in the $k$-th SPRT. Hence,
\begin{equation}
\begin{aligned}
P(\text{Type-II error})
&=P\Big(\bigcap_{j=2}^{m}\big\{K_1\text{ is accepted in the $j$-th SPRT}\big\}\Big)\\
&\le P\big(K_1\text{ is accepted in the $k$-th SPRT}\big)\\
&=\beta\ (=\alpha). \label{P4:Equation 16}
\end{aligned}
\end{equation}

\paragraph{Average sample numbers.} In the context of the $j$-th SPRT, let
$\mathrm{ASN}_{j,K_1}$ and $\mathrm{ASN}_{j,K_j}$ denote the average sample
numbers under $K_1$ and $K_j$, respectively, for the usual SPRT. From \citet[p.~479]{rao1973}, as in \citet[Remark~7]{KunduJhaBhandari2026arxiv}, as
$\alpha$ and $\beta$ tend to $0$, according to the notation of Section \ref{P4:Section 3.3},
\[
\mathrm{ASN}_{j,K_1}\approx-\frac{\log\beta}{\eta^{(1)}_{1j}}
\qquad\text{and}\qquad
\mathrm{ASN}_{j,K_j}\approx\frac{\log\alpha}{\eta^{(j)}_{1j}} .
\]
We keep the two error probabilities identical, i.e.,
$\log\alpha=\log\beta=\log(\mathrm{PICS})$, where $\mathrm{PICS}$ denotes the
probability of incorrect selection of each of the $(m-1)$ SPRTs. Under this
condition,
\begin{equation} \label{P4:Equation 17}
\begin{aligned}
\log(\mathrm{PICS}) &\approx -\eta^{(1)}_{1j}\cdot\mathrm{ASN}_{j,K_1}+o\big(\mathrm{ASN}_{j,K_1}\big),\\
\log(\mathrm{PICS}) &\approx \eta^{(j)}_{1j}\cdot\mathrm{ASN}_{j,K_j}+o\big(\mathrm{ASN}_{j,K_j}\big),
\end{aligned}
\qquad j=2(1)m.
\end{equation}
This gives the relation between $\mathrm{PICS}$ and the average sample number
of each of the $(m-1)$ SPRTs for the usual SPRT. If, instead, Method $\Mm$ is
used for adaptive allocation, the average sample numbers change to
$\mathrm{ASN}^{(A)}_{j,K_1}$ and $\mathrm{ASN}^{(A)}_{j,K_j}$, which satisfy
\begin{equation} \label{P4:Equation 18}
\mathrm{ASN}^{(A)}_{j,K_1}\approx\mathrm{ASN}_{j,K_1}+M^*_{j1},
\qquad
\mathrm{ASN}^{(A)}_{j,K_j}\approx\mathrm{ASN}_{j,K_j}+M^*_{jj},
\qquad j=2(1)m,
\end{equation}
where $M^*_{j1}$ and $M^*_{jj}$ are finite non-negative constants. They are
finite by the results of Section \ref{P4:Section 3}: by Lemma \ref{P4:Lemma 3.1} and Remark \ref{P4:Remark 4}, only finitely many allocations are incorrect.

\paragraph{The combined stopping time.} We have
$\tau=\max_{2\le j\le m}SN_j$, where $SN_j$ is the sample number of the $j$-th
SPRT in the relevant context, and $\tau$ is the
combined stopping time in the same context. As $\mathrm{PICS}\to0$,
$SN_j/\mathrm{ASN}_j\to1$ with probability $1$
\citep[see, ][]{siegmund1985}, i.e.,
$SN_j=\mathrm{ASN}_j+o(\mathrm{ASN}_j)$. Hence, writing $E(\tau^{(A)})$ for
the expected combined sample number in the adaptive context,
\begin{equation} \label{P4:Equation 19}
E(\tau)=\max_{2\le j\le m}\mathrm{ASN}_j+o\big(E(\tau)\big)
\qquad\text{and}\qquad
E\big(\tau^{(A)}\big)\approx E(\tau)+M^*,
\end{equation}
where $M^*$ is a finite non-negative constant in the relevant context.

\begin{theorem}[Asymptotic efficiency] \label{P4:Theorem 4.1}
For the testing problem $\mathcal H_0$ versus $\mathcal H_1$ of
Section \ref{P4:Section 4.3}, the asymptotic efficiency of the proposed adaptive SPRT rule, compared with the classical SPRT defined in the same context, equals $1$.
\end{theorem}

\begin{proof}
Keeping $\mathrm{PICS}$ fixed as in \eqref{P4:Equation 17}, we obtain $E(\tau)$, the
average sample number at the final stopping time for the classical SPRT, and
$E(\tau^{(A)})$, the same for the proposed adaptive SPRT rule. The asymptotic
efficiency of the proposed adaptive SPRT rule, compared with the correspondingly
defined classical SPRT, is
\[
\lim\frac{E(\tau)}{E\big(\tau^{(A)}\big)}\qquad\big(\text{as }E(\tau)\to\infty,
\text{ i.e., as }\mathrm{PICS}\to0\big).
\]
By \eqref{P4:Equation 19}, the two expected values differ only by the finite constant
$M^*$, while $E(\tau)\to\infty$. Hence the limit equals $1$.
\end{proof}

\begin{remark} \label{P4:Remark 7}
The constants $M^*_{j1}$, $M^*_{jj}$ and $M^*$ in \eqref{P4:Equation 18} and \eqref{P4:Equation 19} play the role of $N_1^*$ in \citet[(8)]{KunduJhaBhandari2026arxiv}: the additional observations in the adaptive context arise from incorrect allocations, whose expected total number is bounded by $N_2^*$ (Lemma \ref{P4:Lemma 3.1}) and approximately by $N_1^*$ (Theorem \ref{P4:Theorem 3.2}). As in \citet[Remark~9]{KunduJhaBhandari2026arxiv}, all the results of this section are asymptotic, and are validated in this asymptotic sense.
\end{remark}

\section{Example} \label{P4:Section 5}

Let $f_k\sim N(\theta_k,1)$, $k=1(1)m$, with $\theta_1>\theta_k$ for
$k=2(1)m$, so that $f_1$ is the best density, and write
$\Delta_k=\theta_1-\theta_k>0$. Then
\[
Z_i^{(j)}(k,l)=\log\frac{f_k(X_{ij})}{f_l(X_{ij})}
=(\theta_k-\theta_l)\Big(X_{ij}-\frac{\theta_k+\theta_l}{2}\Big),
\]
which is normally distributed. Under $H_1$, $X_{ij}\sim N(\theta_j,1)$, and
\[
\eta^{(1)}_{k1}=-\tfrac12\Delta_k^2,\qquad
\sigma^{(1)2}_{k1}=\Delta_k^2,\qquad
\eta^{(j)}_{1j}=-\tfrac12\Delta_j^2,\qquad
\sigma^{(j)2}_{1j}=\Delta_j^2,
\]
so that $\sigma^2/\eta^2=4/\Delta^2$ and $\sigma^4/\eta^4=16/\Delta^4$ for each
comparison. Since the $W_i^{(j)}(k,l)$ are
normal, the normal approximation in Remark \ref{P4:Remark 5} is exact, and
$\mu^{(j)}_{4,kl}=3\sigma^{(j)4}_{kl}$, so that the terms involving $\zeta(3)$ vanish. From Lemma \ref{P4:Lemma 3.1} and Theorem \ref{P4:Theorem 3.2},
\begin{align*}
N_2^{*}&=8\pi^2\Big[m\sum_{k=2}^{m}\frac{1}{\Delta_k^4}
+\sum_{j=2}^{m}\frac{1}{\Delta_j^4}\Big]
=8\pi^2(m+1)\sum_{j=2}^{m}\frac{1}{(\theta_1-\theta_j)^4},\\
N_1^{*}&=\frac12\Big[m\sum_{k=2}^{m}\frac{4}{\Delta_k^2}
+\sum_{j=2}^{m}\frac{4}{\Delta_j^2}\Big]
=2(m+1)\sum_{j=2}^{m}\frac{1}{(\theta_1-\theta_j)^2}.
\end{align*}

\section{Concluding Remarks} \label{P4:Section 7}

This paper develops a likelihood-based adaptive sequential procedure for a setting involving more than two competing treatments. The proposed allocation mechanism, Method $M^{(m)}$, extends the likelihood-driven approach to multiple data streams while accommodating a feature that does not arise in the two-treatment case: the possibility that none of the streams favours the best density at a given step. The incorporation of the fallback mechanism addresses this difficulty and ensures that the allocation scheme remains operational even when the observed likelihood evidence is temporarily inconclusive.

A central feature of the proposed method is the introduction of the incorrect allocation number (IAN), which provides a comprehensive measure of allocation errors across the streams. Under a suitable fourth-moment condition on the log-likelihood ratio statistics, we establish an explicit upper bound for its expectation that is uniform in the number of steps. Consequently, the limiting expected IAN is finite, which further implies that, with probability one, each inferior stream receives only finitely many allocations. In addition, a closed-form approximation to the limiting expected IAN is obtained in terms of the means and variances of the corresponding log-likelihood ratio statistics. Thus, the extent of incorrect allocation can be assessed through quantities determined by the underlying distributions, without requiring the explicit evaluation of the entire allocation process.

The allocation procedure is subsequently incorporated into a sequential testing framework through $m-1$ simultaneous SPRTs, each comparing the best density with one of its competitors. The tests are conducted using observations from the stream having the largest current sample size. The resulting procedure retains the prescribed control over the testing errors, while the additional expected sample requirement arising from adaptive allocation remains bounded. In particular, as the error probabilities approach zero, the ratio of the average sample numbers of the classical and adaptive procedures converges to one. This establishes that the reduction in exposure to inferior treatments is achieved without an asymptotic loss in sampling efficiency.

The normal location model in Section 5 illustrates the general results, yielding tractable expressions that show how treatment separation affects the magnitude of expected incorrect allocations. The simulation study further examines the finite-sample performance of the proposed procedure.

The present formulation assumes that the competing densities are distinct, known, and continuous, together with the moment condition required for the principal upper-bound result. Extending the methodology to settings in which the treatment distributions contain unknown parameters would therefore be a natural direction for further investigation. Other possibilities include examining alternative allocation criteria and broader distributional families, as well as studying the finite-sample behaviour of the procedure under varying degrees of separation among the competing treatments. Such developments may further broaden the applicability of likelihood-based adaptive sequential methods in multi-treatment experiments.

\bibliography{references}

\begin{thebibliography}{32}
\providecommand{\natexlab}[1]{#1}
\providecommand{\url}[1]{\texttt{#1}}
\expandafter\ifx\csname urlstyle\endcsname\relax
  \providecommand{\doi}[1]{doi: #1}\else
  \providecommand{\doi}{doi: \begingroup \urlstyle{rm}\Url}\fi

\bibitem[Armitage(1950)]{Armitage1950}
P.~Armitage.
\newblock Sequential analysis with more than two alternative hypotheses, and its relation to discriminant function analysis.
\newblock \emph{Journal of the Royal Statistical Society: Series B (Methodological)}, 12\penalty0 (1):\penalty0 137--144, 1950.
\newblock \url{https://doi.org/10.1111/j.2517-6161.1950.tb00050.x}.

\bibitem[Bandyopadhyay et~al.(2020)Bandyopadhyay, Mukherjee, and Biswas]{BandyopadhyayMukherjeeBiswas2020}
Uttam Bandyopadhyay, Shirsendu Mukherjee, and Atanu Biswas.
\newblock Adaptive two-treatment three-period crossover design for normal responses.
\newblock \emph{Brazilian Journal of Probability and Statistics}, 34\penalty0 (2):\penalty0 291--303, 2020.
\newblock \url{https://doi.org/10.1214/18-BJPS427}.

\bibitem[Bechhofer(1954)]{Bechhofer1954}
Robert~E. Bechhofer.
\newblock A single-sample multiple decision procedure for ranking means of normal populations with known variances.
\newblock \emph{The Annals of Mathematical Statistics}, 25\penalty0 (1):\penalty0 16--39, 1954.
\newblock \url{https://www.jstor.org/stable/2236511}.

\bibitem[Berry and Fristedt(1985)]{BerryFristedt1985}
Donald~A. Berry and Bert Fristedt.
\newblock \emph{Bandit Problems: Sequential Allocation of Experiments}.
\newblock Chapman \& Hall, London, 1985.

\bibitem[Bhandari et~al.(2007)Bhandari, Dutta, and Niyogi]{Bhandari2007}
Subir~Kumar Bhandari, Ritabrata Dutta, and Rajarshi~Guha Niyogi.
\newblock Study of optimal adaptive rule in testing problem.
\newblock In \emph{Advances in Multivariate Statistical Methods}. World Scientific, Singapore, 2007.

\bibitem[Bhandari et~al.(2009)Bhandari, De, Mandal, Pradhan, and Ghosh]{Bhandari2009}
Subir~Kumar Bhandari, Shyamal~Krishna De, Siddhartha Mandal, Santanu Pradhan, and Biswajit Ghosh.
\newblock Study of optimal adaptive rule in testing composite hypothesis.
\newblock \emph{Sequential Analysis}, 28\penalty0 (3):\penalty0 394--405, 2009.
\newblock \url{https://doi.org/10.1080/07474940903041852}.

\bibitem[Biswas et~al.(2008)Biswas, Bandyopadhyay, and Bhattacharya]{BiswasBandyopadhyayBhattacharya2008}
Atanu Biswas, Uttam Bandyopadhyay, and Rahul Bhattacharya.
\newblock Response-adaptive designs in {P}hase {III} clinical trials.
\newblock In \emph{Statistical Advances in the Biomedical Sciences}, pages 33--53. John Wiley \& Sons, Ltd, New Jersey, 2008.
\newblock \url{https://doi.org/10.1002/9780470181218.ch3}.

\bibitem[Biswas et~al.(2020)Biswas, Bhattacharya, and Das]{BiswasBhattacharyaDasS2020}
Atanu Biswas, Rahul Bhattacharya, and Soumyadeep Das.
\newblock A multi-treatment response adaptive design for ordinal categorical responses.
\newblock \emph{Statistical Methods in Medical Research}, 29\penalty0 (3):\penalty0 827--836, 2020.
\newblock \url{https://doi.org/10.1177/0962280219846152}.

\bibitem[Chernoff(1959)]{Chernoff1959}
Herman Chernoff.
\newblock Sequential design of experiments.
\newblock \emph{The Annals of Mathematical Statistics}, 30\penalty0 (3):\penalty0 755--770, 1959.
\newblock \url{http://www.jstor.org/stable/2237415}.

\bibitem[Das(2024{\natexlab{a}})]{DasR2024}
Radhakanta Das.
\newblock An optimal sequential design in ethical allocation with an adaptive interim analysis.
\newblock \emph{Journal of Nonparametric Statistics}, 36\penalty0 (3):\penalty0 547--572, 2024{\natexlab{a}}.
\newblock \url{https://doi.org/10.1080/10485252.2023.2223322}.

\bibitem[Das(2024{\natexlab{b}})]{DasS2024}
Soumyadeep Das.
\newblock A two armed optimal response adaptive randomization for ordinal categorical responses with possible misclassification.
\newblock \emph{Sequential Analysis}, 43\penalty0 (2):\penalty0 131--146, 2024{\natexlab{b}}.
\newblock \url{https://doi.org/10.1080/07474946.2023.2295264}.

\bibitem[Das et~al.(2023)Das, Bhattacharya, and Biswas]{DasSBhattacharyaBiswas2023}
Soumyadeep Das, Rahul Bhattacharya, and Atanu Biswas.
\newblock Multi-arm covariate adjusted response adaptive designs for ordinal outcome clinical trials.
\newblock \emph{Statistical Methods in Medical Research}, 32\penalty0 (1):\penalty0 88--99, 2023.
\newblock \url{https://doi.org/10.1177/09622802221133558}.

\bibitem[Dragalin et~al.(1999)Dragalin, Tartakovsky, and Veeravalli]{DragalinTartakovskyVeeravalli1999}
Vladimir~P. Dragalin, Alexander~G. Tartakovsky, and Venugopal~V. Veeravalli.
\newblock Multihypothesis sequential probability ratio tests---{Part I}: Asymptotic optimality.
\newblock \emph{IEEE Transactions on Information Theory}, 45\penalty0 (7):\penalty0 2448--2461, 1999.
\newblock \url{https://doi.org/10.1109/18.796383}.

\bibitem[Feller(1971)]{Feller1971}
William Feller.
\newblock \emph{An Introduction to Probability Theory and Its Applications}, volume~II.
\newblock John Wiley \& Sons, New York, 2nd edition, 1971.

\bibitem[Garivier and Kaufmann(2016)]{GarivierKaufmann2016}
Aur{\'e}lien Garivier and Emilie Kaufmann.
\newblock Optimal best arm identification with fixed confidence.
\newblock In \emph{29th Annual Conference on Learning Theory {COLT}}, volume~49 of \emph{Proceedings of Machine Learning Research}, pages 998--1027, Columbia University, New York, USA, 2016.
\newblock \url{https://proceedings.mlr.press/v49/garivier16a.html}.

\bibitem[Hu and Rosenberger(2006)]{HuRosenberger2006}
Feifang Hu and William~F. Rosenberger.
\newblock \emph{The Theory of Response-Adaptive Randomization in Clinical Trials}.
\newblock John Wiley \& Sons, Hoboken, New Jersey, 2006.
\newblock \url{https://doi.org/10.1002/047005588X}.

\bibitem[Ivanova and Rosenberger(2000)]{IvanovaRosenberger2000}
Anastasia Ivanova and William~F. Rosenberger.
\newblock A comparison of urn designs for randomized clinical trials of k $>$ 2 treatments.
\newblock \emph{Journal of Biopharmaceutical Statistics}, 10\penalty0 (1):\penalty0 93--107, 2000.
\newblock \url{https://doi.org/10.1081/BIP-100101016}.

\bibitem[Kaufmann et~al.(2016)Kaufmann, Capp{{\'e}}, and Garivier]{Kaufmannetal2016}
Emilie Kaufmann, Olivier Capp{{\'e}}, and Aur{{\'e}}lien Garivier.
\newblock On the complexity of best-arm identification in multi-armed bandit models.
\newblock \emph{Journal of Machine Learning Research}, 17\penalty0 (1):\penalty0 1--42, 2016.
\newblock \url{http://jmlr.org/papers/v17/kaufman16a.html}.

\bibitem[Kundu et~al.(2025)Kundu, Jha, and Bhandari]{KunduJhaBhandari2025}
Sampurna Kundu, Jayant Jha, and Subir~Kumar Bhandari.
\newblock To study properties of a known procedure in adaptive sequential sampling design.
\newblock \emph{Sequential Analysis}, 44\penalty0 (4):\penalty0 451--463, 2025.
\newblock \url{https://doi.org/10.1080/07474946.2025.2533328}.

\bibitem[Kundu et~al.(2026)Kundu, Jha, and Bhandari]{KunduJhaBhandari2026arxiv}
Sampurna Kundu, Jayant Jha, and Subir~Kumar Bhandari.
\newblock Adjusting {SPRT} for an asymptotically efficient procedure with finite number of applications of less effective treatment.
\newblock \emph{arXiv preprint}, 2026.
\newblock \url{https://doi.org/10.48550/arXiv.2511.20061}.

\bibitem[Lorden(1977)]{Lorden1977}
Gary Lorden.
\newblock Nearly-optimal sequential tests for finitely many parameter values.
\newblock \emph{The Annals of Statistics}, 5\penalty0 (1):\penalty0 1--21, 1977.
\newblock \url{https://www.jstor.org/stable/2958758}.

\bibitem[Paulson(1964)]{Paulson1964}
Edward Paulson.
\newblock A sequential procedure for selecting the population with the largest mean from $k$ normal populations.
\newblock \emph{The Annals of Mathematical Statistics}, 35\penalty0 (1):\penalty0 174--180, 1964.
\newblock \url{https://www.jstor.org/stable/2238027}.

\bibitem[Rao(1973)]{rao1973}
C.~Radhakrishna Rao.
\newblock Theory of statistical inference.
\newblock In \emph{Linear Statistical Inference and Its Applications}, pages 444--515. Wiley, New Delhi, 1973.
\newblock \url{https://doi.org/10.1002/9780470316436.ch7}.

\bibitem[Rosenberger et~al.(2001)Rosenberger, Stallard, Ivanova, Harper, and Ricks]{Rosenbergeretal2001}
William~F. Rosenberger, Nigel Stallard, Anastasia Ivanova, Cherice~N. Harper, and Michelle~L. Ricks.
\newblock Optimal adaptive designs for binary response trials.
\newblock \emph{Biometrics}, 57\penalty0 (3):\penalty0 909--913, 2001.
\newblock \url{https://doi.org/10.1111/j.0006-341X.2001.00909.x}.

\bibitem[Siegmund(1985)]{siegmund1985}
David Siegmund.
\newblock \emph{Sequential Analysis}.
\newblock Springer, New York, 1st edition, 1985.
\newblock https://doi.org/10.1007/978-1-4757-1862-1.

\bibitem[Song and Fellouris(2017)]{SongFellouris2017}
Yanglei Song and Georgios Fellouris.
\newblock Asymptotically optimal, sequential, multiple testing procedures with prior information on the number of signals.
\newblock \emph{Electronic Journal of Statistics}, 11\penalty0 (1):\penalty0 338--363, 2017.
\newblock \url{https://doi.org/10.1214/17-EJS1223}.

\bibitem[Tartakovsky et~al.(2014)Tartakovsky, Nikiforov, and Basseville]{TartakovskyNikiforovBasseville2014}
Alexander Tartakovsky, Igor Nikiforov, and Mich{\`e}le Basseville.
\newblock \emph{Sequential Analysis}.
\newblock Chapman \& Hall/CRC, New York, 1st edition, 2014.
\newblock \url{https://doi.org/10.1201/b17279}.

\bibitem[Tsopelakos and Fellouris(2023)]{TsopelakosFellouris2023}
Aristomenis Tsopelakos and Georgios Fellouris.
\newblock Sequential anomaly detection under sampling constraints.
\newblock \emph{IEEE Transactions on Information Theory}, 69\penalty0 (12):\penalty0 8126--8146, 2023.
\newblock \url{https://doi.org/10.1109/TIT.2022.3177142}.

\bibitem[Wald and Wolfowitz(1948)]{WaldWolfitz1948}
A.~Wald and J.~Wolfowitz.
\newblock Optimum character of the sequential probability ratio test.
\newblock \emph{The Annals of Mathematical Statistics}, 19\penalty0 (3):\penalty0 326--339, 1948.
\newblock \url{https://www.jstor.org/stable/2235638}.

\bibitem[Wald(1947)]{Wald1947}
Abraham Wald.
\newblock \emph{Sequential Analysis}.
\newblock John Wiley \& Sons, Ltd, New York, 1947.

\bibitem[Wei and Durham(1978)]{WeiDurham1978}
L.J. Wei and S.~Durham.
\newblock The randomized play-the-winner rule in medical trials.
\newblock \emph{Journal of the American Statistical Association}, 73\penalty0 (364):\penalty0 840--843, 1978.
\newblock \url{https://doi.org/10.1080/01621459.1978.10480109}.

\bibitem[Zelen(1969)]{Zelen1969}
M.~Zelen.
\newblock Play the winner rule and the controlled clinical trial.
\newblock \emph{Journal of the American Statistical Association}, 64\penalty0 (325):\penalty0 131--146, 1969.
\newblock \url{https://doi.org/10.1080/01621459.1969.10500959}.

\end{thebibliography}

\end{document}